\documentclass[reqno,a4paper,11pt]{article}

\usepackage{CJK,amsmath,amsthm,dsfont,amsfonts,amssymb,fancyhdr}
\usepackage{enumerate}
\usepackage{bbm,color,soul,supertabular,longtable,verbatim,extarrows}
\usepackage{titlesec}
\usepackage{cite}
\usepackage[export]{adjustbox}
\usepackage{graphicx,multirow,bm,rotating}
\usepackage[title]{appendix}
\usepackage{booktabs,multirow,makecell}
\usepackage{tikz}
\usepackage[noblocks]{authblk}
\usepackage{ulem}
\usepackage{cancel}
\usepackage{subfigure}
\usepackage[top=2cm,bottom=2cm,left=2.6cm,right=2cm]{geometry}
\usepackage{hyperref}
\usepackage{caption}
\usepackage{needspace}
\usepackage{algorithm}
\usepackage{algorithmic}
\usepackage{amsmath,amssymb}
\hypersetup{hidelinks}

\newtheorem{theorem}{Theorem}
\theoremstyle{definition}

\theoremstyle{plain}
\newtheorem{lemma}[theorem]{Lemma}

\newtheoremstyle{noparens}
  {}{}
  {\itshape}{}
  {\bfseries}{.}
  { }
  {\thmname{#1}\thmnumber{ #2}\mdseries\thmnote{ #3}}

\theoremstyle{noparens}

\newtheorem{propositionNoParens}[theorem]{Proposition}

\newcommand{\calP}{\mathcal P}
\newcommand{\calQ}{\mathcal Q}

\title{\textbf{Optimal edge-fault-tolerant unpaired disjoint path covers of star graphs}\thanks{This work was supported by Beijing Natural Science Foundation (Grant No. 1252010).}}

\author{
 Meiqin Wang, \quad  Min Xu\thanks{\hangindent=1.5em Corresponding author. \newline {\em E-mail address:} xum@bnu.edu.cn (M. Xu).}, \quad  Ning Zhang}

\date{}
\begin{document}
\maketitle
\vspace{-2em}

\begin{center}
    \emph{School of Mathematical Sciences, Beijing Normal University,} \\
    \emph{Key Laboratory of Mathematics and Complex Systems, Ministry of Education,} \\
    \emph{Beijing, 100875, China}
\end{center}

\renewcommand\abstractname{Abstract}
\begin{abstract}
Given a network $G$ and two disjoint vertex sets $S$,~$T$ with $|S|=|T|=k$, a \(k\)-disjoint path cover (\(k\)-DPC) from \(S\) to \(T\) is composed of \(k\) vertex-disjoint paths whose vertex sets partition \(V(G)\), with each path having one endpoint in \(S\) and the other in \(T\). A $k$-DPC is paired if a prescribed correspondence between $S$ and $T$ is realized, and unpaired otherwise.

For the $n$-dimensional star graph $S_n$ with bipartition $(V_0,V_1)$, we prove that for any $S\subseteq V_0,$ $T\subseteq V_1$ with $|S|=|T|=k$ and any edge-fault set $F$, $S_n-F$ admits an unpaired $k$-DPC if $|F|+k\le n-2$ and $n\ge 4$. Moreover, the result is best possible. This result extends the known fault-free $k$-disjoint path cover result and the edge-fault-tolerant results for $k=1$ and $k=2$ in $S_n$.
\end{abstract}

\section{Introduction}\label{sec:intro}

\quad\,\,An interconnection network links the processors of a parallel or distributed system. The topological structure of such a network has a direct influence on communication overhead, routing efficiency, and overall system reliability.  Such a network is often modeled by a graph: vertices stand for processors and edges stand for communication links.  Under this model, path embedding is a basic problem.  A path represents a linear array, so an algorithm designed for a linear array can also run on a path embedded in the network~\cite{9}. For this reason, long paths are basic objects in the study of interconnection networks. In a graph $G = (V, E)$, a Hamiltonian path is a path that visits every vertex in $V$ exactly once, and a graph is Hamiltonian connected if every two distinct vertices can be joined by a Hamiltonian path. 
A bipartite graph \(G=(V_0 \cup V_1,E)\) is Hamiltonian laceable if every pair of vertices, one taken from \(V_0\) and the other from \(V_1\), can be the two endpoints of a Hamiltonian path of \(G\).

A Hamiltonian path uses one path to visit every vertex.  In some tasks, several paths are needed at the same time.  If these paths are vertex-disjoint and together cover all vertices, they form a disjoint path cover.  Thus, a disjoint path cover gives separate routes and also uses every processor in the network.  
Let $G$ be a graph, and let $S=\{s_1,\ldots,s_k\}$ and $T=\{t_1,\ldots,t_k\}$ be two disjoint vertex sets. 
A \(k\)-disjoint path cover (\(k\)-DPC) from \(S\) to \(T\) is composed of \(k\) vertex-disjoint paths whose union is \(V(G)\), with each path having one endpoint in \(S\) and the other in \(T\). The cover is {paired} if each $s_i$ must be joined to a given $t_i$.  It is {unpaired} if the pairing between $S$ and $T$ is not fixed.
A graph \(G\) is said to be unpaired \(k\)-disjoint path coverable if, for any two disjoint vertex sets \(S,T\) of cardinality \(k\), there exists an unpaired \(k\)-DPC joining \(S\) and \(T\). For a nonnegative integer \(f\), \(G\) is called {\(f\)-edge-fault-tolerant unpaired \(k\)-disjoint path coverable} if \(G-F\) remains unpaired \(k\)-disjoint path coverable for every \(F\subseteq E(G)\) with \(|F|\le f\).
 Here, the vertices in $S$ are called {sources}, those in $T$ are called {sinks}, and the vertices in $S\cup T$ are called {terminals}.  When $G$ is bipartite with parts $V_0$ and $V_1$, we assume throughout that $S \subseteq V_0$ and $T \subseteq V_1$. Thus, a bipartite graph $G$ is Hamiltonian laceable if and only if $G$ is unpaired $1$-disjoint path coverable. 

 The $n$-dimensional star graph $S_n$, whose definition is given in Section \ref{sec:prelim}, was introduced as an alternative to the hypercube \cite{AkersHarelKrishnamurthy1987}. It is bipartite, vertex-transitive and edge-transitive, and it has a useful recursive structure into lower-dimensional star graphs \cite{LiTanHsu2004}. This recursive structure plays a key role in the fault-tolerance analysis of $S_n$ \cite{PSLI2019,PSLI2020,QiaoMeng2025}.
Recently, Qiao and Meng \cite{QiaoMeng2025} proved that $S_n$ is unpaired $k$-disjoint path coverable for every $1\le k\le n-2$, and that the upper bound $n-2$ is best possible.

Since link failures may occur during network operation, fault tolerance has become an essential concern in interconnection network research.  Fault-tolerant disjoint path covers have been studied in several families of interconnection networks \cite{kim2011disjoint,dvorak2024paired}. For star graphs, Li, Tan and Hsu \cite{LiTanHsu2004} proved that $S_n$ is $(n-3)$-edge-fault-tolerant Hamiltonian laceable. More recently, Qiao, Meng and Sabir \cite{QiaoMengSabir2024} proved that $S_n$ is $(n-4)$-edge-fault-tolerant unpaired $2$-disjoint path coverable, and showed that this fault bound is best possible.

 The fault-free result allows $k\le n-2$ \cite{QiaoMeng2025}. For $k=1$, up to $n-3$ faulty edges may be tolerated \cite{LiTanHsu2004}, and for $k=2$, up to $n-4$ faulty edges may be tolerated \cite{QiaoMengSabir2024}. In each of these results, the parameters satisfy
\[
|F|+k\le n-2.
\]
In this paper, we prove that for every positive integer $k$, the graph $S_n-F$ remains unpaired $k$-disjoint path coverable under the constraint stated above. In particular, the known fault-free $k$-DPC theorem and the edge-fault-tolerant cases $k=1$ and $k=2$ are obtained as special cases of one sharp result.

\begin{theorem}\label{thm:main}
Let $S_n$ be the $n$-dimensional star graph, and $F\subseteq E(S_n)$, for $n\ge4$. If $|F|+k\le n-2$, then $S_n-F$ is unpaired $k$-disjoint path coverable for every positive integer $k$.  Moreover, the result is best possible.
\end{theorem}

The remainder of the paper is organized as follows.  Section~\ref{sec:prelim} introduces notation and the structural properties of star graphs used in the proof.  Section~\ref{sec:proof} proves Theorem~\ref{thm:main}.  The final section gives concluding remarks.

\Needspace{8\baselineskip}
\section{Preliminaries}\label{sec:prelim}

\quad\,\,In this paper, we only consider finite, simple, and undirected labeled graphs. All graph-theoretic terminology and notation not explicitly defined herein follow the standard monograph \cite{BondyMurty2008}.

Let $S_n=(V,E)$ be the $n$-dimensional star graph, where
\[
V=\{x_1x_2\cdots x_n\mid \{x_1,x_2,\ldots,x_n\}=\{1,2,\ldots,n\}\}.
\]
For $x=x_1x_2\cdots x_n\in V$ and $r\in\{2,\ldots,n\}$, the vertex $x^{(r)}$ is obtained from $x$ by interchanging its first and $r$-th coordinates, i.e.,
$x^{(r)}=x_r\,x_2\cdots x_{r-1}\,x_1\,x_{r+1}\cdots x_n.$
Then
\[
E=\bigl\{(x,x^{(r)})\mid x\in V,\ 2\le r\le n\bigr\}.
\]

Every edge exchanges the first entry with the $r$-th entry of a permutation, so it joins two permutations of opposite parity. Hence $S_n$ is bipartite, with parts $V_0(S_n)$ and $V_1(S_n)$ consisting of the even and odd permutations, called white and black vertices, respectively. Moreover, $|V(S_n)|=n!$ and $S_n$ is $(n-1)$-regular.

For $r\in\{2,\ldots,n\}$, an edge of the form $(x,x^{(r)})$ is an $r$-dimensional edge, and $E_r$ denotes the set of all such edges, that is,
$E_r=\bigl\{(x,x^{(r)})\mid x\in V\bigr\}.$
Clearly,
$E(S_n)=\bigcup_{r=2}^{n}E_r.$

For $r\in\{2,\ldots,n\}$ and $i\in[n]$, the subgraph induced by the vertices with $x_r=i$ is
\[
H_i^{(r)}=S_n\bigl[\{x=x_1x_2\cdots x_n\in V\mid x_r=i\}\bigr].
\]

\begin{propositionNoParens}[\cite{Li-TK2005}]\label{prop:decomp}
For every $r\in\{2,\ldots,n\}$, $S_n-E_r$ is $n$ vertex-disjoint copies of $S_{n-1}$, $H_1^{(r)},H_2^{(r)}$,\\$\ldots,H_n^{(r)}$, whose vertex sets partition $V(S_n)$.
\end{propositionNoParens}

When the decomposition is taken along the $n$th dimension, we write $H_i=H_i^{(n)}$ $(i\in[n])$ for simplicity. That is, 
\[S_n-E_n=\bigcup_{i=1}^{n}H_i.\] 
The $n$-dimensional edges are then called {outgoing edges}. If $x=x_1 x_2\cdots x_{n-1}i\in H_i$, then $x^{(n)}=i x_2\cdots x_{n-1}x_1$ is the unique outgoing neighbor of $x$. Hence the set of all outgoing edges, $E_n$, is a perfect matching of $S_n$.

\begin{propositionNoParens}[\cite{QiaoMeng2025}]\label{prop:external-structure}
Let $n\ge4$ and $i,j\in[n]$ with $i\ne j$.
\begin{enumerate}[$(1)$]
\item There are $(n-2)!$ pairwise vertex-disjoint outgoing edges between $H_i$ and $H_j$. Exactly $(n-2)!/2$ of them have their black endpoint in $H_i$ and their white endpoint in $H_j$.
\item Let $xy$ be an edge in $H_i$. Then $x^{(n)}$ and $y^{(n)}$ belong to two distinct copies $H_p$ and $H_q$, where $p,q\ne i$.
\end{enumerate}
\end{propositionNoParens}

\begin{lemma}\label{lem:known-results}
For $n\ge4$, the following statements hold.
\begin{enumerate}[$(1)$]
\item If $|F|\le n-3$, then $S_n-F$ is Hamiltonian laceable \cite{LiTanHsu2004}.
\item If $|F|\le n-4$, then $S_n-F$ is unpaired $2$-disjoint path coverable \cite{QiaoMengSabir2024}.
\item If $F=\varnothing$ and $1\le k\le n-2$, then $S_n$ is unpaired $k$-disjoint path coverable \cite{QiaoMeng2025}.
\end{enumerate}
\end{lemma}

\section{Proof of the main theorem}\label{sec:proof}

\quad\,\,In this section, we prove Theorem \ref{thm:main}, which we restate here for clarity.

\medskip
\noindent\textbf{Theorem~\ref{thm:main}.}
\itshape
Let $S_n$ be the $n$-dimensional star graph, and $F\subseteq E(S_n)$, for $n\ge4$. If $|F|+k\le n-2$, then $S_n-F$ is unpaired $k$-disjoint path coverable for every positive integer $k$.  Moreover, the result is best possible.
\normalfont

\begin{proof}
 Let $S\subseteq V_0(S_n)$ and $T\subseteq V_1(S_n)$ with $|S|=|T|=k$, and let $f=|F|$. We prove the theorem by induction on $n$. Lemma~\ref{lem:known-results} settles all cases with  $k=1$,  $k=2$, or $f=0$. For \(n=4\), the condition \(f+k\le 2\) gives that the only possible pairs are \((k,f)=(1,0),(1,1),(2,0)\), all of which are covered.
For \(n=5\), the condition \(f+k\le 3\) gives that the only possible pairs are \((k,f)=(1,0),(1,1),(1,2),(2,0),(2,1),(3,0)\), all of which are covered.
Thus \(n=4\) and \(n=5\) are settled as base cases.
Assume that the theorem holds for $S_{n-1}$ and consider $S_n$ with $n\ge6$.

We may therefore assume that $f\ge1$ and $k\ge3$. Since $S_n$ is edge-transitive, we may assume that $F$ contains an outgoing edge. 
For the decomposition $H_1,\ldots,H_n$, put
$F_i=F\cap E(H_i)$ and $f_i=|F_i|$. Since at least one faulty edge is
outgoing, we have $f_i\le f-1$  for $i\in[n].$
For $i\in[n]$, let $S_i=S\cap V(H_i)$, $T_i=T\cap V(H_i)$, $s_i=|S_i|$, and $t_i=|T_i|$.

For any two distinct indices $i,j\in[n]$, by Proposition~\ref{prop:external-structure}, exactly $\displaystyle\frac{(n-2)!}{2}$ outgoing edges join $V_1(H_i)$ to $V_0(H_j)$. Since $|T_i|+|S_j|\le2k$ and $k\le n-f-2$, we have
{\small\begin{align*}
&\frac{(n-2)!}{2}-f-|T_i|-|S_j|\\
\ge &\frac{(n-2)!}{2}-f-2k\\
\ge &\frac{(n-2)!}{2}-f-2(n-f-2)\\
\ge &3(n-2)-f-2(n-f-2)\\
= &n+f-2 \ge n-f-2,
\end{align*}}
where the third inequality uses $\displaystyle\frac{(n-2)!}{2}\ge3(n-2)$ for $n\ge6$. The outgoing edges form a perfect matching, so there exist at least $n-f-2$ pairwise vertex-disjoint
fault-free outgoing edges from $V_1(H_i)$ to $V_0(H_j)$, none of which
meets $S\cup T$.

Next, we prove the result in the following two cases.

\medskip
\noindent\textbf{Case 1.} There is an $i\in[n]$ with $s_i\ne t_i$.

Put $d_i=s_i-t_i$ and partition $[n]$ into
\[
\begin{aligned}
 I_1&=\{i\in[n]:d_i>0\},&
 I_2&=\{i\in[n]:d_i<0\},\\
 I_3&=\{i\in[n]:s_i=t_i=0\},&
 I_4&=\{i\in[n]:s_i=t_i>0\}.
\end{aligned}
\]
Both $I_1$ and $I_2$ are nonempty, and
 $\displaystyle\sum_{i\in I_1}d_i=\sum_{j\in I_2}|d_j|\le k.$
\begin{figure}[!htbp]
    \centering
    \includegraphics[width=\textwidth]{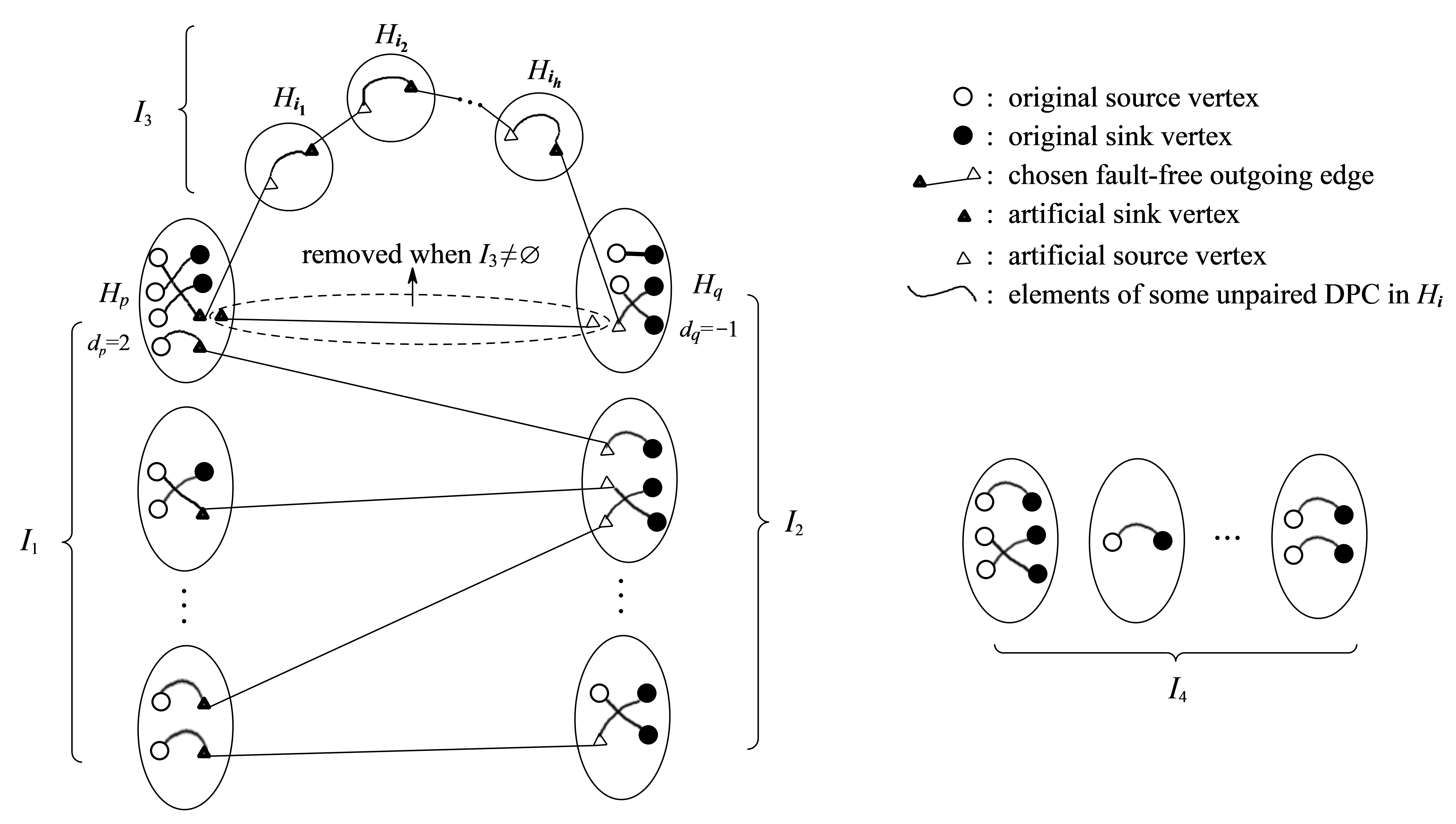}
    \caption{The construction in Case $1$.}\label{fig:case1}
\end{figure}

Choose nonnegative integers $m_{ij}$, for $i\in I_1$ and $j\in I_2$, satisfying

\begin{equation*}
 \sum_{j\in I_2}m_{ij}=d_i\quad(i\in I_1),
 \qquad
 \sum_{i\in I_1}m_{ij}=|d_j|\quad(j\in I_2).
 \label{eq:lambda}
\end{equation*}

For each $i\in I_1$ and $j\in I_2$, we have
$0\le m_{ij}\le k\le n-f-2$. By the discussion above, there exist $m_{ij}$ pairwise vertex-disjoint fault-free
outgoing edges from $V_1(H_i)$ to $V_0(H_j)$ avoiding $S\cup T$.

If $I_3=\varnothing$, let $M$ be the set of all edges chosen above. Otherwise, write $I_3=\{i_1,\ldots,i_h\}$ and choose $p\in I_1$, $q\in I_2$ with $m_{pq}>0$. Remove from $M$ one selected edge joining $V_1(H_p)$ to $V_0(H_q)$, and add to $M$ a fault-free edge from $V_1(H_p)\setminus T$ to $V_0(H_{i_1})\setminus S$, a fault-free edge from $V_1(H_{i_1})\setminus T$ to $V_0(H_{i_2})\setminus S$, $\ldots$, and a fault-free edge from $V_1(H_{i_h})\setminus T$ to $V_0(H_q)\setminus S$.

Let $V(M)$ denote the set of endpoints of the edges in $M$. In each $H_i$,
set
\[
 S_i'=S_i\cup\bigl(V(M)\cap V_0(H_i)\bigr),\qquad
 T_i'=T_i\cup\bigl(V(M)\cap V_1(H_i)\bigr).
\]
The added white and black vertices are artificial sources and sinks,
respectively. By the above construction,
\begin{equation*}
 |S_i'|=|T_i'|=:k_i=
 \begin{cases}
 s_i, & i\in I_1,\\
 t_i, & i\in I_2,\\
 1,   & i\in I_3,\\
 s_i=t_i, & i\in I_4.
 \end{cases}
 \label{eq:local-ki}
\end{equation*}
Indeed, for $i\in I_1$, $H_i$ has $d_i$ artificial sinks and no artificial sources. For $i\in I_2$, $H_i$ has $|d_i|$ artificial sources and no artificial sinks. For $i\in I_3$, $H_i$ contains one artificial source and one artificial sink, and no endpoint is added in $H_i$ for $i\in I_4$.
In particular, $1\le k_i\le k$ gives
\begin{equation*}
                  f_i+k_i\le(f-1)+k\le n-3=(n-1)-2.
                  \label{eq:case1-localbound}
\end{equation*}
The induction hypothesis therefore gives an unpaired $k_i$-DPC
$\mathcal P_i$ of $H_i-F_i$ joining $S_i'$ and $T_i'$ for each $i\in[n]$.

In fact, let $\mathcal P$ be the edge induced subgraph of $S_n$ with edge set
$E\Big(\bigcup_{i=1}^{n}\mathcal P_i\Big)\cup M$.
 We claim $\mathcal P$ is an unpaired $k$-DPC of $S_n-F$ joining $S$ and $T$. Figure \ref{fig:case1} provides a schematic illustration of this construction.

Each connected component of $\mathcal P$ is either a local path from some $\mathcal P_i$, or several local paths from $\bigcup_{i=1}^{n}\mathcal P_i$ connected end to end by edges in $M$.  Every component starts at a vertex in $S$ and ends at a vertex in $T$, so each has exactly two distinct endpoints and hence contains no cycle. Thus every component is a path. Edges in $M$ have pairwise distinct endpoints avoiding $S\cup T$, and each $\mathcal P_i$ is a vertex‑ disjoint path cover of $H_i-F_i$. Therefore these paths are pairwise vertex‑ disjoint. Since $\bigcup_{i=1}^{n}\mathcal P_i$ covers $V(S_n)$, these paths cover all vertices of $S_n$. 
 Each path has one endpoint in $S$ and one in $T$, and there are exactly $k$ such paths. Consequently, $\mathcal P$ yields the required unpaired $k$-DPC.

\noindent\textbf{Case 2.} $s_i=t_i$ for all $i\in[n]$.

Since $k\ge 1$, there exists some $i\in[n]$ such that $s_i\geq1$. Without loss of generality, assume $s_1=t_1\geq1$. Thus,
\[
                      f_1+s_1\le(f-1)+s_1\le(f-1)+k\le n-3.
\]
The induction hypothesis therefore gives an unpaired $s_1$-DPC $\calP_1$ of
$H_1-F_1$ joining $S_1$ and $T_1$.

Give a direction to each path in $\mathcal P_1$ from its white source to black sink, and collect all black-to-white edges on these paths.
 Since the $s_1$ paths partition $V(H_1)$ with $|V(H_1)|=(n-1)!$, the total number of such inner edges is
\begin{equation*}
                         \frac{(n-1)!}{2}-s_1.           \label{eq:reversecount}
\end{equation*}
Since $s_1\leq n-3$ and $n\geq 6$, we have
\[
 \frac{(n-1)!}{2}-s_1
 \ge \frac{(n-1)!}{2}-(n-3)
 >2(n-2)
\geq 2(f+k)
\geq f+|S\setminus S_1|+|T\setminus T_1|.
\]
Hence we may select an edge $yx$ on a path $P=\langle s,\ldots,y,x,\ldots,t\rangle\in\mathcal P_1$ from $s\in S_1$ to $t\in T_1$, with $y$ black, $x$ white, $yy^{(n)}$ and $xx^{(n)}$ fault-free, and $\{y^{(n)},x^{(n)}\}\cap(S\cup T)=\emptyset$. Since $yx\in E(H_1)$, Proposition~\ref{prop:external-structure}~($2$) implies that $y^{(n)}$ and $x^{(n)}$ lie in two distinct copies outside $H_1$, say $y^{(n)}\in H_p$ and $x^{(n)}\in H_q$ for distinct $p,q\in [n]\setminus\{1\}$, and, as an outgoing edge changes parity, $y^{(n)}\in V_0(S_n)$ while $x^{(n)}\in V_1(S_n)$.

Let $I=[n]\setminus\{1\}$ and define
\[
 \widehat S=(S\setminus S_1)\cup\{y^{(n)}\},\qquad
 \widehat T=(T\setminus T_1)\cup\{x^{(n)}\}.
\]
These are disjoint opposite-colour terminal sets of common size
                              $k'=k-s_1+1.$
They satisfy $f+k'=f+k-s_1+1\le n-2.$ Since $y^{(n)}\in\widehat S$ and $x^{(n)}\in\widehat T$ lie in the distinct copies $H_p$ and $H_q$, respectively, $\widehat S$ and $\widehat T$ are not balanced between these copies.
Similar to the discussion in case $1$, we obtain an unpaired $k'$-DPC $\calQ$ of $ S_n\left[\,\bigcup_{i\in I} V(H_i)\,\right] - F$ joining $\widehat S$ and
$\widehat T$.

\begin{figure}[!htbp]
    \centering
    \includegraphics[width=0.85\textwidth]{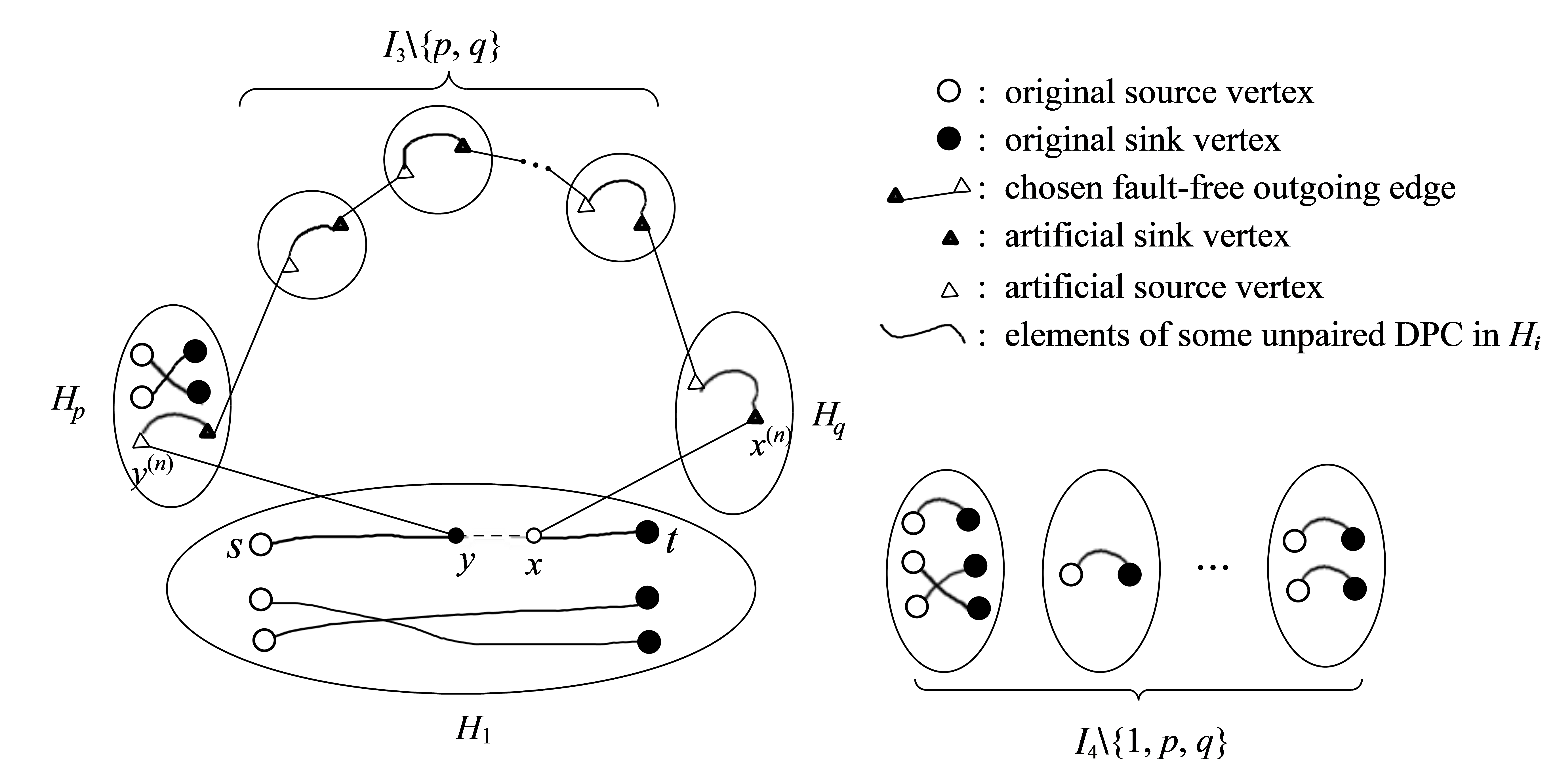}
    \caption{The construction in Case $2$ when $y^{(n)}$ and $x^{(n)}$ are endpoints of the same
path in $\calQ$.}\label{fig:case22}
\end{figure}
If $y^{(n)}$ and $x^{(n)}$ are the two endpoints of the same
path $Q_0\in\calQ$, replace $P$ and $Q_0$ by
\[
 P[s,y]+yy^{(n)}+Q_0+x^{(n)}x+P[x,t].                         
\]
Define
$\mathcal{R}=\big(\mathcal{P}_1\setminus\{P\}\big)\cup\big(\mathcal{Q}\setminus\{Q_0\}\big)\cup \big\{P[s,y]+yy^{(n)}+Q_0+x^{(n)}x+P[x,t]\big\}.$ Figure \ref{fig:case22} provides a schematic illustration of this construction.

\begin{figure}[!htbp]
    \centering
    \includegraphics[width=0.85\textwidth]{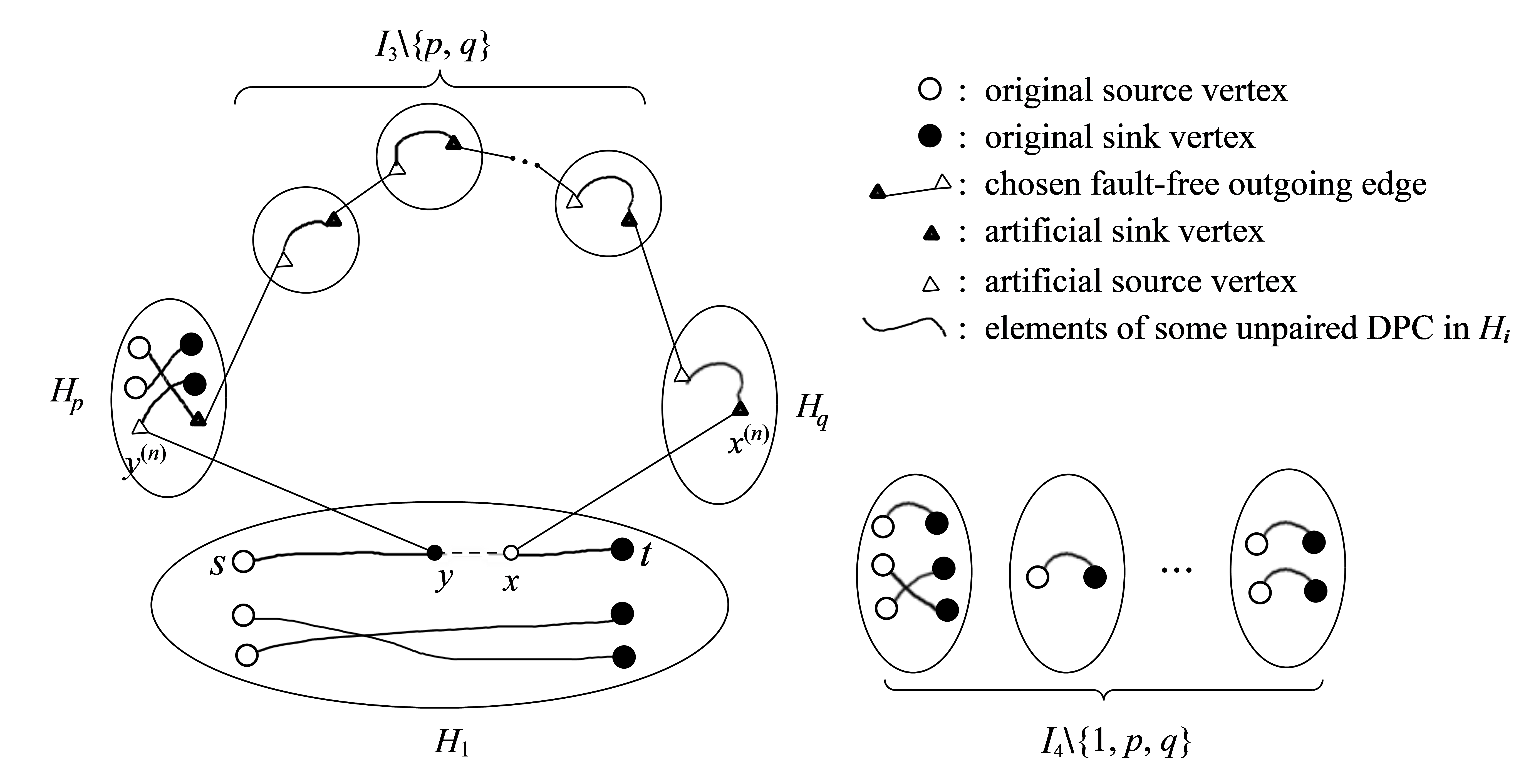}
    \caption{The construction in Case $2$ when $y^{(n)}$ and $x^{(n)}$ belong to two distinct paths in $\calQ$.}\label{fig:case2}
\end{figure}

If they belong to two different paths $Q_{y^{(n)}},Q_{x^{(n)}}\in\calQ$, then $Q_{y^{(n)}}$ joins
$y^{(n)}$ to an original sink in $T\setminus T_1$, while $Q_{x^{(n)}}$ joins an original
source in $S\setminus S_1$ to $x^{(n)}$.  Replace $P,Q_{y^{(n)}},Q_{x^{(n)}}$ by
\[
 P[s,y]+yy^{(n)}+Q_{y^{(n)}},
 \qquad
 Q_{x^{(n)}}+x^{(n)}x+P[x,t].                                    
\]
Define
$\mathcal{R}=\big(\mathcal{P}_1\setminus\{P\}\big)\cup\big(\mathcal{Q}\setminus\{Q_{y^{(n)}},Q_{x^{(n)}}\}\big)\cup \big\{P[s,y]+yy^{(n)}+Q_{y^{(n)}},\; Q_{x^{(n)}}+x^{(n)}x+P[x,t]\big\}.$ Figure \ref{fig:case2} provides a schematic illustration of this construction.

In either case, the paths in $\mathcal{R}$ are vertex-disjoint, avoid $F$, cover all vertices of $S_n$, and each has one endpoint in $S$ and the other in $T$. Their total number satisfies
\[
s_1+k'-1=s_1+(k-s_1+1)-1=k.
\]
This finishes the induction and establishes the existence claim.

It remains to verify that the result is best possible. Fix a white vertex $v$, select $k$ of its $n-1$ neighbors denoted $t_1,\dots,t_k$, and set $T=\{t_1,\dots,t_k\}$. Let $S$ be any set of $k$ white vertices excluding $v$, and let $F$ be the remaining $n-1-k$ edges incident to $v$. See Figure~\ref{bound} for a schematic illustration.
Then
\[
|F|+k=n-1.
\]
Suppose a $k$-DPC exists in $S_n-F$ covering all vertices. Then the non-terminal vertex $v$ would have degree two within this cover. If $k=1$, $v$ has only one fault-free neighbor. For $k\ge 2$, since vertices in $T$ are path endpoints, the component containing $v$ would be a path with both endpoints in $T$. Both situations are contradictory. Hence the condition $|F|+k\le n-2$ is best possible.
\begin{figure}[!htbp]
    \centering
    \includegraphics[width=0.45\textwidth]{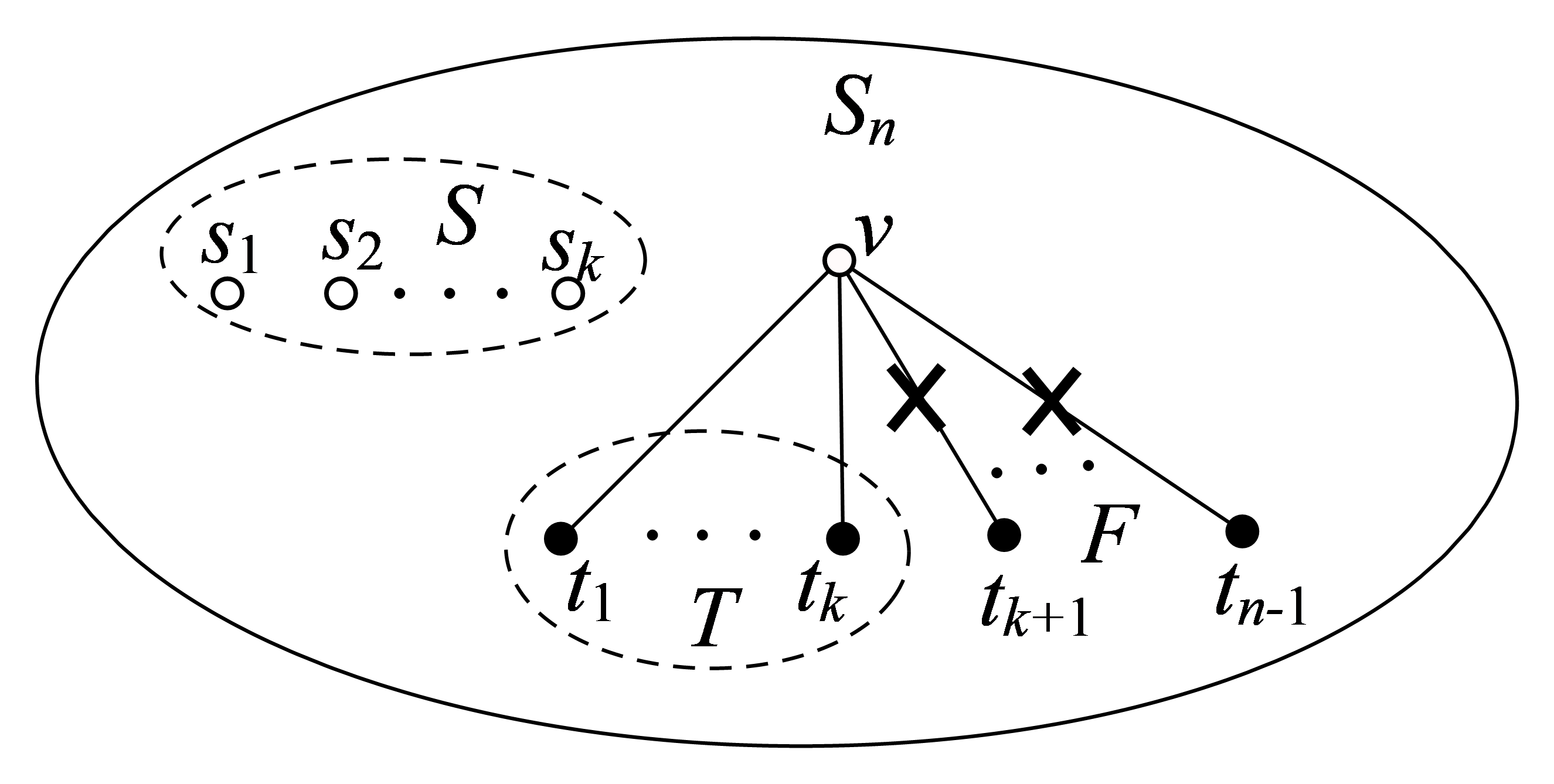}
    \caption{The sharpness construction for $|F|+k=n-1.$}\label{bound}
\end{figure}
\end{proof}

\section{Conclusion}\label{Conclusion}

\quad\,\,In this work, we have studied the unpaired $k$-disjoint path cover problem for star graphs $S_n$ with faulty edges. We obtain the sharp condition $|F|+k \leq n-2$, which guarantees the existence of a spanning $k$-DPC in $S_n-F$, and confirm that the result is best possible.

\end{document}